\documentclass[11pt]{amsart}
\usepackage{mathrsfs,latexsym,amsfonts,amssymb}
\newtheorem{theorem}{Theorem}[section]
\newtheorem{lemma}[theorem]{Lemma}
\newtheorem{corollary}[theorem]{Corollary}
\newtheorem{question}[theorem]{Question}

\theoremstyle{definition}
\newtheorem{definition}[theorem]{Definition}

\newtheorem{example}[theorem]{Example}

\newcommand{\Sc}{\mathcal{S}_c}
\newcommand{\Nf}{\mathcal{N}}

\begin{document}

\title[Generalized metric properties on hyperspaces of convergent sequences]
{Generalized metric space properties on hyperspaces of non-trivial convergent sequences}

\author{Fucai Lin}
  \address{(Fucai Lin): School of mathematics and statistics,
  Minnan Normal University, Zhangzhou 363000, P. R. China}
  \email{linfucai@mnnu.edu.cn; linfucai2008@aliyun.com}

\author{Chuan Liu}
\address{(Chuan Liu)Department of Mathematics,
Ohio University Zanesville Campus, Zanesville, OH 43701, USA}
\email{liuc1@ohio.edu}

\thanks{The first author is supported by Fujian Provincial Natural Science Foundation of China (No: 2024J02022).}


\begin{abstract}
For a Hausdorff space $X$, let $\Sc(X)$ be the hyperspace consisting of all non-trivial convergent sequences of $X$, endowed with the Vietoris topology. We study the relations of generalized metric properties between the space $X$ and its hyperspace $\Sc(X)$. We firstly prove that $X$ has an $\omega^\omega$-base if and only if $\Sc(X)$ has an $\omega^\omega$-base. We also prove that if $\Sc(X)$ is sequential, then $X$ is sequential; that if $\Sc(X)$ is Fr\'echet--Urysohn, then $X$ is strongly Fr\'echet--Urysohn; and that weak first-countability and symmetrizability are reflected by $\Sc(X)$. As applications, we show that if $\Sc(X)$ is monotonically normal and $X$ has at least two limit points, then $X$ is stratifiable, and we characterize the metrizability, the point-countable base property and the $\aleph$-space property of $X$ in terms of $\Sc(X)$. Moreover, we give an example to show that  there exists a Hausdorff semi-metrizable space $X$ such
that $\Sc(X)$ is not semi-metrizable. Finally, we prove that if $\Sc(X)$ is $g$-metrizable, then both $\Sc(X)$ and $X$ are metrizable.
\end{abstract}

\maketitle

\section{Introduction}

Given a topological space $X$, the hyperspace $2^X$ (respectively, $\mathcal{K}(X)$) of all nonempty closed (respectively, compact) subsets of $X$ equipped with the Vietoris topology is one of the classical objects of general topology, and the interplay between the topological properties of $X$ and those of its hyperspace has been studied extensively since Michael's pioneering work; see \cite{B1993,BHPV1987,CL2025,CLL2026,CMMO2021,CHV2004,GO2015,H2003,LL2023,LL2022,MPP2018}. A central and recurring theme is to determine which (generalized) metric properties are preserved or reflected by the passage from a space $X$ to a hyperspace of $X$.

In this paper we focus on a specific hyperspace introduced by Garc\'ia-Ferreira and Ortiz-Castillo \cite{GO2015}, namely the hyperspace $\Sc(X)$ of all non-trivial convergent sequences of a space $X$, endowed with the Vietoris topology. This hyperspace has attracted considerable attention in recent years; besides \cite{GO2015}, we refer the reader to the papers of Maya, Pellicer-Covarrubias and Pichardo-Mendoza \cite{MPP2018}, of Capul\'in, Maya, Mondrag\'on-Chigora and Orozco-Zitli \cite{CMMO2021}, and of Cai, Lin and Liu \cite{CLL2026}. In these works, various topological properties of $\Sc(X)$ --- such as connectedness, dimension, Baire and categorical properties, cardinal invariants, metrizability and several generalized metric properties --- were investigated, and in particular the question of when a property of $\Sc(X)$ is shared by $X$ (or, conversely, when a property of $X$ is shared by $\Sc(X)$) was studied.

The purpose of the present paper is to continue this line of research, with emphasis on generalized metric properties. Our main results are the following.

\begin{itemize}
\item $X$ has an $\omega^\omega$-base if and only if $\Sc(X)$ has an $\omega^\omega$-base (Theorem~\ref{t2}).
\item $\Sc(S_2)$ contains a closed copy of the sequential fan $S_\omega$, and $\Sc(S_\omega)$ contains a closed copy of the Arens space $S_2$ (Theorems~\ref{t3} and \ref{t4}).
\item If $\Sc(X)$ is sequential, then $X$ is sequential; if $\Sc(X)$ is Fr\'echet--Urysohn, then $X$ is strongly Fr\'echet--Urysohn (Theorems~\ref{sequential} and \ref{t5}).
\item If $\Sc(X)$ is weakly first-countable, then $X$ is weakly first-countable (Theorem~\ref{weakly-first-countable}), and the converse fails (Example~\ref{example}).
\item If $\Sc(X)$ is monotonically normal and $|L_X|\ge 2$, then $X$ is stratifiable (Theorem~\ref{stratifiable}).
\item $\mathcal{K}(X)$ is metrizable if and only if $\Sc(X)$ is metrizable if and only if $\Sc(X)$ is a La\v{s}nev space if and only if $X$ is metrizable (Theorem~\ref{metrizable}).
\item Characterizations of the point-countable base property and of the $\aleph$-space property of $X$ in terms of $\Sc(X)$ (Theorems~\ref{t6} and \ref{t7}).
\item There exists a Hausdorff semi-metrizable space $X$ such
that $\Sc(X)$ is not semi-metrizable. (Theorem~\ref{ttttt})
\item If $\Sc(X)$ is symmetrizable, then $X$ is symmetrizable (Theorem~\ref{symmetrizable}).
\end{itemize}

The paper is organized as follows. In Section~\ref{sec:pre} we fix the notation and collect the definitions and preliminary facts used throughout. Section~\ref{sec:omega} is devoted to the characterization of those spaces $\Sc(X)$ that admit an $\omega^\omega$-base. In Section~\ref{sec:weak} we study the weakly countable axioms of $\Sc(X)$, namely sequentiality, the Fr\'echet--Urysohn property and weak first-countability. Finally, in Section~\ref{sec:gen} we investigate several generalized metric properties of $\Sc(X)$, including monotone normality, stratifiability, metrizability, the $\aleph$-space property and symmetrizability.

\section{Preliminaries}\label{sec:pre}

Throughout this paper all spaces are assumed to be Hausdorff, and we always assume that $|L_X|\ge 1$ for every space $X$ under consideration, where
\begin{equation*}
L_X=\bigl\{x\in X: x \text{ is the limit of a non-trivial convergent sequence in } X\bigr\}.
\end{equation*}
Thus $L_X$ is the set of all points of $X$ that are limits of non-trivial convergent sequences, and we refer to the points of $L_X$ as the \emph{limit points} of $X$.

Let $X$ be a space. A subset $S$ of $X$ is a \emph{non-trivial convergent sequence} if $S=\{x\}\cup\{x_n:n\in\omega\}$, where $x_n\to x$, $x\neq x_n$ for every $n$, and $x_n\neq x_m$ for distinct $n,m$. We put
$$
\Sc(X)=\{S\subseteq X:\ S\ \text{is a non-trivial convergent sequence}\},
$$
considered as a subspace of the hyperspace $\mathrm{CL}(X)$ of nonempty closed subsets of $X$ endowed with the Vietoris topology. Recall that a base of the Vietoris topology consists of all sets of the form
$$
\langle \mathcal{U}\rangle=\Big\{A\in\mathrm{CL}(X): A\subseteq
\bigcup\mathcal{U}\ \text{and}\ A\cap U\neq\emptyset\ \text{for every}\
U\in\mathcal{U}\Big\},
$$
where $\mathcal{U}$ ranges over finite families of open subsets of $X$. We write
$\langle U_0,U_1,\dots,U_k\rangle$ instead of $\langle\{U_0,U_1,\dots,U_k\}\rangle$. For an open subset $U$ of $X$ we shall also use the standard notation
$$
U^{+}=\{A\in\mathrm{CL}(X): A\subseteq U\}
\qquad\text{and}\qquad
U^{-}=\{A\in\mathrm{CL}(X): A\cap U\neq\emptyset\}.
$$
Thus $U^{+}$ and $U^{-}$ are the two canonical subbasic open sets of the Vietoris topology. The symbol $\mathcal{K}(X)$ denotes the hyperspace of all nonempty compact subsets of $X$, again endowed with the Vietoris topology.

We shall frequently use the two classical test spaces in the theory of sequential and Fr\'echet--Urysohn spaces. The \emph{sequential fan} $S_\omega$ is the space
$$
S_\omega=\{x\}\cup\{x_i(n): i,n\in\omega\},
$$
where all points $x_i(n)$ are isolated and, for each $n\in\omega$, the sequence $\{x_i(n)\}_{i\in\omega}$ converges to $x$ as $i\to\infty$. The \emph{Arens space} $S_2$ is the space
$$
S_2=\{x\}\cup\{x_n:n\in\omega\}\cup\{x_i(n): i,n\in\omega\},
$$
where $x_n\to x$ as $n\to\infty$ and, for each $n\in\omega$, $x_i(n)\to x_n$ as $i\to\infty$; all points $x_n$ and $x_i(n)$ are isolated.

We now recall the generalized metric properties considered in this paper as follows.

A space $X$ is \emph{sequential} if every sequentially open subset of $X$ is open, and it is \emph{Fr\'echet--Urysohn} if for every $A\subseteq X$ and every $x\in\overline A$ there is a sequence in $A$ converging to $x$. A Fr\'echet--Urysohn space is \emph{strongly Fr\'echet--Urysohn} if it contains no closed copy of the sequential fan $S_\omega$. A space $X$ is \emph{first-countable} if every point has a countable local base. A family $\mathcal P$ of subsets of $X$ is a \emph{network} at $x\in X$ if $x\in\bigcap\mathcal P$ and every neighborhood of $x$ contains some member of $\mathcal P$; it is a \emph{$cs^*$-network} at $x$ if, whenever $\{x_n:n\in\omega\}$ is a sequence converging to $x$ and $U$ is a neighborhood of $x$, there is $P\in\mathcal P$ with $P\subseteq U$ such that the sequence is frequently in $P$. The space $X$ has \emph{countable $cs^*$-character} if every point has a countable $cs^*$-network. A family $\mathcal P$ of subsets of $X$ is an \emph{$sn$-network} at $x$ if every member of $\mathcal P$ is a sequential neighborhood of $x$ and every neighborhood of $x$ contains some member of $\mathcal P$; $X$ is \emph{$sn$-first-countable} if every point has a countable $sn$-network.

A space $X$ is \emph{monotonically normal} if there is an operator $H$ assigning to each pair $(x,U)$, where $x\in U$ is open, an open set $H(x,U)$ with $x\in H(x,U)\subseteq U$ such that $H(x,U)\cap H(y,V)\neq\emptyset$ implies $x\in V$ or $y\in U$. A space $X$ is \emph{stratifiable} if it is monotonically normal and has a $\sigma$-discrete network. A space $X$ is \emph{semi-metrizable} if it admits a symmetric $d:X\times X\to[0,\infty)$ such that the family $\{B_d(x,\varepsilon):\varepsilon>0\}$ is a neighborhood base at $x$ for every $x\in X$; it is \emph{symmetrizable} if the topology is induced by a symmetric $d$ in the sense that a set $U$ is open if and only if for every $x\in U$ there is $\varepsilon>0$ with $B_d(x,\varepsilon)\subseteq U$. A regular space $X$ is an \emph{$\aleph$-space} if it has a $\sigma$-locally-finite $cs^*$-network. A space is a \emph{La\v{s}nev space} if it is the closed image of a metric space. Finally, $X$ has a \emph{weak base} if there is a collection $\{\mathcal P_x:x\in X\}$ of families of subsets of $X$ such that each $\mathcal P_x$ is a network at $x$ and a set $U$ is open in $X$ whenever $x\in U$ implies that some $P\in\mathcal P_x$ is contained in $U$; $X$ is \emph{weakly first-countable} if each $\mathcal P_x$ is countable, and $X$ is \emph{$g$-metrizable} if it has a $\sigma$-locally-finite weak base.

The following lemma, taken from \cite{CMMO2021}, describes a natural way in which closed subsets of $X$ are embedded into $\Sc(X)$ by means of a fixed convergent sequence. It is the basic tool that we shall use to transfer properties from $\Sc(X)$ back to $X$.

\begin{lemma}\label{closed-subset}
\cite[Lemma 2.2]{CMMO2021} Let $A$ be a closed subset of a space $X$ and $C$ be a convergent sequence with $C\cap A=\emptyset$. Then $M=\{C\cup\{x\}: x\in A\}$ is a closed subset of $\Sc(X)$.
\end{lemma}

We begin with a result of Cai, Lin and Liu \cite{CLL2026} asserting that the hyperspace operation $\Sc$ preserves the character exactly.

\begin{theorem}\label{t1}
\cite[Theorem 2.4]{CLL2026} For a space $X$, $\chi(X)=\chi(\Sc(X))$.
\end{theorem}

The next proposition provides a useful decomposition of $X$ into two closed pieces, each embedded in $\Sc(X)$, together with a closed two-to-one map. It will be used repeatedly to lift properties from $\Sc(X)$ to $X$ when $X$ has at least two limit points.

\begin{lemma}\label{p1}
\cite[Proposition 2.5]{CLL2026} For a space $X$, if $|L_X|\geq 2$, then there exist two closed subsets $X_1$ and $X_2$ of $X$ such that $X=X_1\cup X_2$, where each $X_i$ is homeomorphic to a closed subset of $\Sc(X)$, and there exists a closed two-to-one map $f: X_1\oplus X_2\to X$.
\end{lemma}

\section{The characterization of $\mathcal{S}_c(X)$ with an $\omega^\omega$-base}\label{sec:omega}

Let $\omega^{\omega}$ be the set of all functions $\omega\to\omega$, endowed
with the \emph{pointwise} partial order
$\alpha\le\beta$ iff $\alpha(n)\le\beta(n)$ for all $n\in\omega$.
For a space $Z$ and $z\in Z$ we denote by $\Nf(z)$ the family of all open
neighborhoods of $z$ in $Z$. A map $h:\omega^{\omega}\to\Nf(z)$ is called
\emph{cofinal} if for every neighborhood $U$ of $z$ there is
$\alpha\in\omega^{\omega}$ with $h(\alpha)\subseteq U$; i.e., the image of $h$
is a neighborhood base at $z$.

We write $\omega^\omega$ for the set of all functions from $\omega$ to
$\omega$, equipped with the coordinatewise order. Thus, for
$f,g\in\omega^\omega$, we write $f\leq g$ if and only if
$f(k)\leq g(k)$ for every $k\in\omega$.

\begin{definition}\cite{B2017}\label{def:om}
A space $X$ has an $\omega^{\omega}$-\emph{base} if for every point $z\in X$
there is a family $\{B_{\alpha}(z):\alpha\in\omega^{\omega}\}$ of open
neighborhoods of $z$ such that
\begin{enumerate}
\item[(i)] $B_{\beta}(z)\subseteq B_{\alpha}(z)$ whenever $\alpha\le\beta$ in
$\omega^{\omega}$;
\item[(ii)] $\{B_{\alpha}(z):\alpha\in\omega^{\omega}\}$ is a neighborhood base
at $z$.
\end{enumerate}
\end{definition}

The following theorem shows that the property of having an $\omega^\omega$-base is simultaneously preserved and reflected by the hyperspace operation $\Sc$.

\begin{theorem}\label{t2}
Let $X$ be a space. Then $X$ has an $\omega^\omega$-base if and only if $\Sc(X)$ has an $\omega^\omega$-base.
\end{theorem}

\begin{proof} {\bf Necessity.}
Since $X$ has an $\omega^\omega$-base, for each $x\in X$ we may choose
a family
$\{U_{x,\gamma}:\gamma\in\omega^\omega\}$
of open neighborhoods of $x$ that is a local base at $x$ and satisfies
$U_{x,\delta}\subseteq U_{x,\gamma}$ for any $\gamma\leq\delta$.

Fix an arbitrary element
$S=\{x_n:n\in\omega\}\in\Sc(X).$
For each $n\in\omega$ and $\gamma\in\omega^\omega$, abbreviate
$U_{n,\gamma}=U_{x_n,\gamma}.$

We first give an order-preserving correspondence between $\omega^\omega$ and $\omega\times (\omega^\omega)^{\omega}$ as follows.

Indeed, fix a bijection
$p:\omega\times\omega\longrightarrow\omega\setminus\{0\}.$
For each $\alpha\in\omega^\omega$, define
$m_\alpha=\alpha(0)
\quad\text{and}\quad
\gamma^\alpha_n(k)=\alpha\bigl(p(n,k)\bigr)$
for any $n, k\in\omega$.
Thus, $\alpha$ determines both a natural number $m_\alpha$ and a
sequence $(\gamma^\alpha_n)_{n\in\omega}$ of elements of
$\omega^\omega$.
Conversely, given any $m\in\omega$ and any sequence
$(\gamma_n)_{n\in\omega}$ in $\omega^\omega$, there is an
$\alpha\in\omega^\omega$ satisfying $\alpha(0)=m$ and
$\alpha(p(n,k))=\gamma_n(k)$ for all $n,k\in\omega$. Since $p$ is a
bijection, these assignments define $\alpha$ on all of $\omega$.
Furthermore, if $\alpha\leq\beta$, then
$m_\alpha\leq m_\beta
\quad\text{and}\quad
\gamma^\alpha_n\leq\gamma^\beta_n$
for each $n\in\omega.$

For each $\alpha\in\omega^\omega$, let
$G_\alpha=\bigcup_{n\in\omega}U_{n,\gamma^\alpha_n}$
and define
$$B_\alpha(S)=
\left\{
T\in\Sc(X):
T\subseteq G_\alpha
\text{ and }
T\cap U_{n,\gamma^\alpha_n}\ne\varnothing
\text{ for every }n\leq m_\alpha
\right\}.$$
We will show that the family
$\{B_\alpha(S):\alpha\in\omega^\omega\}$
is a monotone local base at $S$.

Clearly, each $B_\alpha(S)$ is an open neighborhood
of $S$. We next verify monotonicity. Indeed, suppose that $\alpha\leq\beta$. Then
$\gamma^\alpha_n\leq\gamma^\beta_n$ for every $n\in\omega$, so the local-base
monotonicity implies
$U_{n,\gamma^\beta_n}\subseteq U_{n,\gamma^\alpha_n}$
for each $n\in\omega,$
hence
$G_\beta\subseteq G_\alpha.$
Now let $T\in B_\beta(S)$. By definition, $T\subseteq G_\beta$, and
therefore $T\subseteq G_\alpha$. Also,
$m_\alpha\leq m_\beta$. Thus, whenever $n\leq m_\alpha$, we also
have $n\leq m_\beta$, and the definition of $B_\beta(S)$ yields
$T\cap U_{n,\gamma^\beta_n}\ne\varnothing.$
Since $U_{n,\gamma^\beta_n}\subseteq U_{n,\gamma^\alpha_n}$, it
follows that
$T\cap U_{n,\gamma^\alpha_n}\ne\varnothing.$
Both defining conditions for membership in $B_\alpha(S)$ are now
satisfied, so $T\in B_\alpha(S)$. We have proved that
$B_\beta(S)\subseteq B_\alpha(S)$ whenever $\alpha\leq\beta$.

Now it remains to prove that this family is a local base at $S$. Let
$$\langle O_1,\ldots,O_r\rangle
=
\left\{
T\in\Sc(X):
T\subseteq\bigcup_{i=1}^r O_i
\text{ and }
T\cap O_i\ne\varnothing
\text{ for every }1\leq i\leq r
\right\}$$
be a basic Vietoris neighborhood of $S$. In particular,
$S\subseteq\bigcup_{i=1}^rO_i$ and
$S\cap O_i\ne\varnothing$
for any $1\leq i\leq r.$

For each $i\in\{1,\ldots,r\}$, choose an index $n_i\in\omega$ such
that $x_{n_i}\in O_i$. This is possible because $S\cap O_i$ is
nonempty. Let
$m=\max\{n_i:1\leq i\leq r\}.$
For each $n\in\omega$, define
$I_n=\{i\in\{1,\ldots,r\}:n_i=n\}.$
Thus, $I_n$ records which of the open sets $O_i$ are witnessed by the
same point $x_n$.

We now choose, for every $n\in\omega$, an index
$\gamma_n\in\omega^\omega$ so that the corresponding neighborhood of
$x_n$ is contained in the union of all the $O_i$, and also in every
$O_i$ for which $n_i=n$.

First suppose that $I_n\ne\varnothing$. For every $i\in I_n$, the
choice of $n_i$ gives $x_n=x_{n_i}\in O_i$. Also,
$x_n\in S\subseteq\bigcup_{i=1}^rO_i$. Hence
$x_n\in
\left(\bigcup_{i=1}^rO_i\right)
\cap
\left(\bigcap_{i\in I_n}O_i\right).$
Clearly, the set on the right is an open neighborhood of $x_n$. Since
$\{U_{n,\gamma}:\gamma\in\omega^\omega\}$ is a local base at $x_n$,
we can choose $\gamma_n\in\omega^\omega$ such that
$U_{n,\gamma_n}
\subseteq
\left(\bigcup_{i=1}^rO_i\right)
\cap
\left(\bigcap_{i\in I_n}O_i\right).$
If instead $I_n=\varnothing$, then $x_n\in S\subseteq\bigcup_{i=1}^rO_i$.
The union $\bigcup_{i=1}^rO_i$ is an open neighborhood of $x_n$, so
the local-base property again allows us to choose $\gamma_n$ such that
$U_{n,\gamma_n}\subseteq\bigcup_{i=1}^rO_i.$

By the encoding described above, there is an
$\alpha\in\omega^\omega$ for which
$m_\alpha=m
\quad\text{and}\quad
\gamma^\alpha_n=\gamma_n
\qquad(n\in\omega).$
We claim that
$B_\alpha(S)\subseteq\langle O_1,\ldots,O_r\rangle.$

To prove the claim, take any $T\in B_\alpha(S)$. For every
$n\in\omega$, our choice of $\gamma_n$ ensures that
$U_{n,\gamma^\alpha_n}=U_{n,\gamma_n}
\subseteq\bigcup_{i=1}^rO_i.$
Consequently,
$G_\alpha
=\bigcup_{n\in\omega}U_{n,\gamma^\alpha_n}
\subseteq\bigcup_{i=1}^rO_i.$
Since $T\subseteq G_\alpha$ by the definition of $B_\alpha(S)$, we
obtain
$T\subseteq\bigcup_{i=1}^rO_i.$
Now it remains to check the lower Vietoris conditions. Fix any
$i\in\{1,\ldots,r\}$. By construction, $n_i\leq m=m_\alpha$. Thus
the definition of $B_\alpha(S)$ gives
$T\cap U_{n_i,\gamma^\alpha_{n_i}}\ne\varnothing.$
Since $i\in I_{n_i}$, the choice of $\gamma_{n_i}$ also gives
$U_{n_i,\gamma^\alpha_{n_i}}
=U_{n_i,\gamma_{n_i}}
\subseteq O_i.$
Therefore $T\cap O_i\ne\varnothing$. Therefore, we have
$T\in\langle O_1,\ldots,O_r\rangle.$
This proves the claim.
Hence
$\{B_\alpha(S):\alpha\in\omega^\omega\}$
is a local base at $S$.

Therefore, $\Sc(X)$ has a
monotone local base indexed by $\omega^\omega$ at $S$.
Since $S$ was arbitrary, every point of $\Sc(X)$ has a
monotone local base indexed by $\omega^\omega$. Therefore,
$\Sc(X)$ has an $\omega^\omega$-base.

{\bf Sufficiency.} Assume that $\Sc(X)$ has an $\omega^\omega$-base. We divide the proof into the following two cases.

\smallskip
{\bf Case 1}: $|L_X|\ge 2$.

\smallskip
Fix an arbitrary $x\in X$. It suffices to prove that $X$ has an $\omega^\omega$-base at the point $x$. Indeed, since $|L_X|\ge 2$, there exist a non-trivial convergent sequence $C\in\Sc(X)$ and an open neighborhood $U$ of $x$ such that $C\cap U=\varnothing$. By \cite[Lemma 1.1]{GO2015}, there exists an embedding of $U$ into $\Sc(X)$. Since the property of having an $\omega^\omega$-base is hereditary with respect to subspaces, we conclude that $U$ has an $\omega^\omega$-base. Consequently, $X$ has an $\omega^\omega$-base at $x$.

\smallskip
{\bf Case 2}: $|L_X|=1$.

\smallskip
Assume that $L_X=\{x_{0}\}$. Pick any $y\in X\setminus\{x_{0}\}$. We first prove that $X$ has an $\omega^\omega$-base at $y$. Indeed, we choose disjoint open sets $U$ and $V$ in $X$ such that $x_{0}\in U$ and $y\in V$. Since $x_{0}$ is the unique limit point of $X$, there exists a convergent sequence $S\subset U$ with $\lim S=x_{0}$. By \cite[Lemma 1.1]{GO2015}, the set $V$ is homeomorphic to a subspace of $\Sc(X)$. Hence $V$ has an $\omega^\omega$-base, and therefore $X$ has an $\omega^\omega$-base at $y$.

Now it remains to show that $X$ has an $\omega^\omega$-base at $x_{0}$. Fix a non-trivial sequence \[ S_0=\{x_{0}\}\cup\{x_n:n\in\omega\}, \] where $x_n\to x_{0}$ as $n\rightarrow\infty$, and for each $n\in\omega$ define \[ S_n=\{x_{0}\}\cup\{x_i:i\ge n\}; \] let \[ \mathcal{B}_n=\{\mathcal{B}_\alpha(n):\alpha\in\omega^\omega\} \] be an $\omega^\omega$-base at $S_n$ in $\Sc(X)$, where $\mathcal{B}_\alpha(n)=\bigcup\{\langle\mathcal{U}_\gamma(n)\rangle: \gamma\in\Gamma_{\alpha}\}$ and each $\mathcal{U}_\gamma(n)$ is a finite family of open subsets of $X$. For each $\alpha\in\omega^\omega$ and $n\in\omega$, put \[ Q_\alpha(n)=\bigcup \mathcal{B}_\alpha(n),\] \[ \mathcal{P}_n=\{Q_\alpha(n):\alpha\in\omega^\omega\} \] and \[ R_\alpha(n)=\bigcap_{i\le n}Q_\alpha(i). \] Given $\alpha\in\omega^\omega$, define $\alpha'\in\omega^\omega$ by \[ \alpha'(k)=\alpha(k+1), \qquad k\in\omega. \] Finally, for each $\alpha\in\omega^\omega$, set \[ R_\alpha=R_{\alpha'}(\alpha(0)). \] We claim that \[ \mathcal{R}=\{R_\alpha:\alpha\in\omega^\omega\} \] is an $\omega^\omega$-base at $x_{0}$.

Indeed, let $U$ be an open neighborhood of $x_{0}$ in $X$. Since $x_n\to x_{0}$ as $n\rightarrow\infty$, there exists $n\in\omega$ such that $S_n\subset U$. Then $U^+$ is an open neighborhood of $S_n$ in $\Sc(X)$. Since $\mathcal{B}_n$ is an $\omega^\omega$-base at $S_n$, there exists $\alpha\in\omega^\omega$ such that \[ S_n\in\mathcal{B}_\alpha(n)\subset U^+. \] Therefore, \[ S_n\subset Q_\alpha(n)=\bigcup\mathcal{B}_\alpha(n)\subset U. \] Choose $\beta\in\omega^\omega$ such that $\beta(0)=n$ and $\beta'=\alpha$. Then \[ x_{0}\in R_\beta =R_{\beta'}(\beta(0)) =R_\alpha(n) \subset Q_\alpha(n) \subset U. \] Hence every neighborhood of $x_{0}$ contains some member of $\mathcal{R}$, that is, $\mathcal{R}$ is a base at the point $x_{0}$ in $X$. Now it suffices to prove that $R_\beta\subset R_\alpha$ for any $\alpha,\beta\in\omega^\omega$ with $\alpha\le\beta$. Take any $\alpha,\beta\in\omega^\omega$ with $\alpha\le\beta$. Then \[ \alpha(0)\le\beta(0) \quad\text{and}\quad \alpha'\le\beta'. \] Hence, for every $i\in\omega$, \[ Q_{\beta'}(i)\subset Q_{\alpha'}(i). \] Therefore, \[ R_\beta =\bigcap_{i\le\beta(0)}Q_{\beta'}(i) \subset \bigcap_{i\le\alpha(0)}Q_{\beta'}(i) \subset \bigcap_{i\le\alpha(0)}Q_{\alpha'}(i) =R_\alpha. \] Therefore, it follows that $\mathcal{R}$ is an $\omega^\omega$-base at $x_{0}$ in $X$.
\end{proof}

\section{The weakly countable axioms of $\mathcal{S}_c(X)$}\label{sec:weak}

In this section we investigate the interplay between the sequential properties of $\Sc(X)$ and those of $X$. The two test spaces $S_2$ and $S_\omega$ introduced in Section~\ref{sec:pre} play a central role. We first show that the hyperspace operation $\Sc$ lifts the Arens space to the sequential fan.

\begin{theorem}\label{t3}
$\Sc(S_2)$ contains a closed copy of $S_\omega$.
\end{theorem}

\begin{proof} Let \[ S_2=\{x\}\cup\{x_n:n\in\omega\}\cup\{x_i(n):i,n\in\omega\}, \] where $x_n\to x$ as $n\rightarrow\infty$ and, for each $n\in\omega$, $x_i(n)\to x_n$ as $i\rightarrow\infty$. Define \[ T=\{x\}\cup\{x_n:n\in\omega\}, \] and, for each $i,n\in\omega$, \[ T_i(n)=T\cup\{x_i(n)\}. \] Then each $T_i(n)\in\Sc(S_2)$ and, for each $n$, \[ T_i(n)\longrightarrow T \qquad (i\to\infty) \] in $\Sc(S_2)$. Let \[ Y=\{T\}\cup\{T_i(n):i,n\in\omega\}. \] Then we have the following claim.

\medskip
\noindent \textbf{Claim.} $Y$ is a closed copy of $S_\omega$.
\medskip

First, we prove that $Y$ is closed in $\Sc(S_2)$. Indeed, let $S\in \Sc(S_2)\setminus Y$. It suffices to find a neighborhood ${\bf U}$ of $S$ in $\Sc(S_2)$ such that ${\bf U}\cap Y=\emptyset$. We divide into the following two cases.

\smallskip
{\bf Case I:} $T\setminus S\neq \emptyset$.
\smallskip

Pick any $a\in T\setminus S$. Then we can choose an open subset $V_S$ such that $S\subset V_S$ and $a\not\in V_S$, which shows that $V_S^+\cap Y=\emptyset$. Now put ${\bf U}=V_S^+$.

\smallskip
{\bf Case II:} $T\subset S$.
\smallskip

We conclude that $|S\setminus T|\geq 2$; otherwise $S=T\cup \{y\}$, where $y\in S_2\setminus T$, which implies that $S\in Y$, which is a contradiction with our assumption. We write $S\setminus T=\{x_{i_1}(k_1), \ldots, x_{i_{n_{0}}}(k_{n_{0}})\}$ for some integer $n_{0}\geq 2$, and choose $f\in\omega^\omega$ such that $f(k_j)>i_j$ for any $j\leq n_{0}$. Let $U=T\cup\{x_i(n): i>f(n), n\in\omega\}$; then $U$ is open in $S_2$. Hence ${\bf U}=\langle U, \{x_{i_1}(k_1)\}, \ldots, \{x_{i_{n_{0}}}(k_{n_{0}})\}\rangle$ is an open neighborhood of $S$; obviously, ${\bf U}\cap Y=\emptyset$.

Next, we prove that $Y$ is homeomorphic to $S_\omega$. Since, for each $n\in\omega$, the sequence $\{T_i(n)\}_{i\in\omega}$ converges to $T$, it remains to prove that for every $f\in\omega^\omega$, the set \[ A_f=\{T_{f(n)}(n):n\in\omega\} \] is closed and discrete in $Y$. Suppose to the contrary that $A_f$ has a cluster point $S\in\Sc(S_2)$. Let \[ V=T\cup\{x_i(n):i>f(n),\ n\in\omega\}. \] Clearly, $V$ is an open subset of $S_2$. Now we consider the following three cases.

\smallskip
{\bf Case 1:} $S=T$.

\smallskip
Since $T\subset V$, the set $V^+$ is an open neighborhood of $T$ in $\Sc(S_2)$. However, \[ V^+\cap A_f=\varnothing, \] because every member of $A_f$ contains the point $x_{f(n)}(n)\notin V$. Hence $T$ cannot be a cluster point of $A_f$, which is a contradiction.

\smallskip
{\bf Case 2:} $S=T_{f(n_0)}(n_0)$ for some $n_0\in\omega$.

\smallskip
Then \[ \langle\{x_{f(n_0)}(n_0)\},V\rangle \] is an open neighborhood of $S$. Moreover, \[ \langle\{x_{f(n_0)}(n_0)\},V\rangle\cap A_f =\{T_{f(n_0)}(n_0)\} =\{S\}. \] Thus $S$ is isolated in $A_f$ and therefore cannot be a cluster point, which is a contradiction.

\smallskip
{\bf Case 3:} $S\neq T$ and $S\notin A_f$.

\smallskip
If $S\setminus T\neq\varnothing$, choose any \[ y\in S\setminus T \] so that $y\neq x_{f(n)}(n)$ for every $n\in\omega$; this is possible because $S\notin A_f$. Then $\{y\}^-$ is an open neighborhood of $S$ in $\Sc(S_2)$, and \[ \{y\}^-\cap A_f=\varnothing, \] contradicting the assumption that $S$ is a cluster point. Therefore $S\subset T$. Since $S\neq T$, choose a point $p\in T\setminus S$. As $S$ is closed, there exists an open set $W\subset S_2$ such that \[ S\subset W \qquad\text{and}\qquad p\notin W. \] Then $W^+$ is an open neighborhood of $S$, and \[ W^+\cap A_f=\varnothing \] because every member of $A_f$ contains the whole set $T$ and hence contains $p$. This again contradicts the assumption that $S$ is a cluster point.

All possible cases lead to contradictions. Hence $A_f$ is closed and discrete in $Y$ for every $f\in\omega^\omega$. Therefore $Y$ is homeomorphic to $S_\omega$. Thus $\Sc(S_2)$ contains a copy of $S_\omega$. \end{proof}

Conversely, $\Sc$ sends the sequential fan to the Arens space, as the next theorem shows.

\begin{theorem}\label{t4}
$\Sc(S_\omega)$ contains a closed copy of $S_2$.
\end{theorem}

\begin{proof}

Let \[ L=\{x\}\cup\{x_i(1):i\in\omega\}. \] For each $i,k\in\omega$, define \[ T_i(k)=L\cup\{x_k(0),x_i(k+2)\}, \] and \[ T_k=L\cup\{x_k(0)\}. \] Then $T_i(k)\to T_k$ as $i\to\infty$, and $T_k\to L$ as $k\to\infty$. Put \[Y=\{L\}\cup\{T_k:k\in\omega\}\cup\{T_i(k):i,k\in\omega\}.\]
We claim that $Y$ is a closed copy of $S_2$ in $\Sc(S_\omega)$.

Indeed, we first show that $Y$ is closed in $\Sc(S_\omega)$. Let $S\in\Sc(S_\omega)\setminus Y$. First assume that $L\setminus S\neq\varnothing$. Then we can choose an open neighborhood $V$ of $x$ in $S_\omega$ such that \[ L\setminus(V\cup S)\neq\varnothing. \] Then $V\cup S$ is an open subset of $S_\omega$, and \[ (V\cup S)^+ \] is an open neighborhood of $S$ satisfying \[ (V\cup S)^+\cap Y=\varnothing. \] Now it remains to assume that $L\subset S$. Hence we consider the following two cases.

\smallskip
\noindent (a) Suppose that $|S\setminus L|=1$. Let \[ S\setminus L=\{y\}, \] where $y=x_{i_0}(k_0)$ for some $k_0\ge2$. Then we can choose an open neighborhood $V$ of $x$ such that \[ \{x_i(0):i\le k_0\}\cap V=\varnothing. \] Then \[ \langle\{x_{i_0}(k_0)\},\,V\cup S\rangle \] is an open neighborhood of $S$ whose intersection with $Y$ is empty.
\smallskip

\noindent (b) Suppose that $|S\setminus L|\ge2$. Choose distinct points \[ x_{i_1}(k_1),\,x_{i_2}(k_2)\in S\setminus L. \] Let $V$ be an open neighborhood of $x$ such that \[ \{x_i(0):i\le \max\{k_1,k_2\}\}\cap V=\varnothing. \] Then \[ \bigl\langle \{x_{i_1}(k_1)\}, \{x_{i_2}(k_2)\}, V\cup L \bigr\rangle \] is an open neighborhood of $S$, and \[ \bigl\langle \{x_{i_1}(k_1)\}, \{x_{i_2}(k_2)\}, V\cup L \bigr\rangle \cap Y=\varnothing. \]

Thus every point of $\Sc(S_\omega)\setminus Y$ has an open neighborhood disjoint from $Y$. Therefore $Y$ is closed in $\Sc(S_\omega)$.

Now we show that, for every $f\in\omega^\omega$, the set \[ \mathbf{B}=\{T_{f(k)}(k):k\in\omega\} \] is closed and discrete. Suppose that $S\in\Sc(S_\omega)$ is a cluster point of $\mathbf{B}$. We divide the proof into the following three cases.

\smallskip
{\bf Case 1:} $S=L$.

\smallskip
Let \[ U=\{x\}\cup\{x_i(1):i\in\omega\} \cup\{x_i(0):i\in\omega\} \cup\{x_i(k):i>f(k-2),\,k\ge2\}. \] Then $U$ is an open subset of $S_\omega$ containing $L$. Hence $U^{+}$ is an open neighborhood of $L$, and \[ U^{+}\cap\mathbf{B}=\varnothing. \] Thus $L$ is not a cluster point of $\mathbf{B}$.

\smallskip
{\bf Case 2:} $S=T_{f(k)}(k)$ for some $k\in\omega$.

\smallskip
Then $x_{f(k)}(k+2)\in S$. The basic neighborhood \[ \{x_{f(k)}(k+2)\}^{-} \] contains $S$, and \[ \{x_{f(k)}(k+2)\}^{-}\cap\mathbf{B} =\{T_{f(k)}(k)\}. \] Hence $S$ is isolated in $\mathbf{B}$. If $S=T_k$ for some $k\in\omega$, let \[ U=L\cup\{x_k(0)\} \cup\{x_i(k+2):i>f(k),\,k\in\omega\}. \] Then $U$ is an open subset of $S_\omega$ containing $T_k$. Therefore, \[ T_k\in U^{+} \] and \[ U^{+}\cap\mathbf{B}=\varnothing. \] Thus $T_k$ is not a cluster point of $\mathbf{B}$.

\smallskip
{\bf Case 3:} $S=T_{i_0}(k_0)$, where $i_0\neq f(k_0)$.

\smallskip
Since $x_{i_0}(k_0+2)\notin T_{f(k)}(k)$ for every $k\in\omega$, the neighborhood \[ \{x_{i_0}(k_0+2)\}^{-} \] contains $S$ and satisfies \[ \{x_{i_0}(k_0+2)\}^{-}\cap\mathbf{B}=\varnothing. \] Therefore $S$ is not a cluster point of $\mathbf{B}$.

Therefore, we conclude that $\mathbf{B}$ is closed and discrete, hence $Y$ is homeomorphic to $S_2$. Then $Y$ is a closed copy of $S_2$ in $\Sc(S_\omega)$.

\end{proof}

As an application of the preceding two embeddings, we obtain that sequentiality is reflected by $\Sc$.

\begin{theorem}\label{sequential}
If $\Sc(X)$ is sequential, then $X$ is sequential.
\end{theorem}

\begin{proof} We consider the following two cases.

\smallskip
{\bf Case 1:} $|L_X|\ge 2$.

\smallskip
Let $S_1,S_2\in \Sc(X)$ be two convergent sequences with \[ \lim S_1\neq \lim S_2. \] By passing to subsequences if necessary, we may assume that $S_1\cap S_2=\varnothing$. Since the limits are distinct, there exist disjoint open sets $U_1$ and $U_2$ such that $S_1\subset U_1$ and $S_2\subset U_2$. Let \[ A_1=X\setminus U_1,\qquad A_2=X\setminus U_2. \] Then $A_1$ and $A_2$ are closed subsets of $X$.
By \cite[Lemma 2.2]{CMMO2021}, each $A_i$ ($i\in\{1, 2\}$) is homeomorphic to a closed subspace of $\Sc(X)$, hence each $A_i$ is sequential. Then $X=A_1\cup A_2$, thus $X$ is sequential.

\smallskip
{\bf Case 2:} $|L_X|=1$.

\smallskip
Fix a convergent sequence $S$ and let $p=\lim S$. For every $x\in X\setminus\{p\}$, choose an open neighborhood $V_x$ of $x$ such that \[ \overline{V_x}\cap (S\setminus\{x\})=\varnothing . \] Passing to a subsequence of $S$ if necessary, we may additionally assume that \[ \overline{V_x}\cap S=\varnothing . \] By the argument of Case~1, $\overline{V_x}$ is sequential. Since there is no nontrivial sequence converging to $x$, the point $x$ is isolated in $\overline{V_x}$, and hence $\{x\}$ is open in $X$. Therefore, $p$ is the unique non-isolated point of $X$. We now show that $X$ is sequential.

Let $A\subset X$ and suppose that \[ x\in \overline{A}\setminus A. \] Since $p$ is the unique non-isolated point of $X$, we must have $x=p$. Moreover, replacing $A$ by $A\setminus S$ if necessary, we may assume that \[ A\subset X\setminus S. \] Define \[ B=\{S\cup\{y\}: y\in A\}. \] Since $x=p\in \overline{A}$, it follows that \[ S\in \overline{B}. \] Because $\Sc(X)$ is sequential, there exists a sequence \[ \{L_n:n\in\omega\}\subset B \] converging to some \[ L\in \overline{B}\setminus B. \] Write \[ L=\{p\}\cup\{z_i:i\in\omega\}, \] and for each $n\in\omega$ put \[ L_n=S\cup\{x_n\}, \qquad x_n\in A. \] We claim that $x_n\to x=p$ as $n\rightarrow\infty$. Indeed, suppose that the sequence $\{x_n\}$ does not converge to $x$; then there exist an open neighborhood $V$ of $p$ and infinitely many elements of the sequence lying outside $V$. Then there is a subsequence $\{x_{n_k}:k\in\omega\}$ such that \[ x_{n_k}\notin V \qquad\text{for all }k\in\omega. \] Since $p$ is the unique accumulation point of $L$, the set $L\setminus V$ is finite. Write \[ L\setminus V=\{z_1,\ldots,z_m\}. \] Then \[ \langle V,\{z_1\},\ldots,\{z_m\}\rangle \] is an open neighborhood of $L$. However, \[ L_{n_k}\notin \langle V,\{z_1\},\ldots,\{z_m\}\rangle \] for every $k\in\omega$, contradicting the fact that $L_{n_k}\to L$ as $k\rightarrow\infty$. Therefore, $x_n\to p=x$ as $n\rightarrow\infty$. Since each $x_n\in A$ and $x\notin A$, we have obtained a sequence in $A$ converging to a point of $\overline{A}\setminus A$. Hence $X$ is sequential.
\end{proof}

The following theorem strengthens the previous one: Fr\'echet--Urysohnness of $\Sc(X)$ forces $X$ to be strongly Fr\'echet--Urysohn.

\begin{theorem}\label{t5}
If $\Sc(X)$ is Fr\'echet--Urysohn, then $X$ is strongly Fr\'echet--Urysohn.
\end{theorem}

\begin{proof} We first show that $X$ is Fr\'echet--Urysohn. Consider the following two cases.

\smallskip
{\bf Case 1:} $|L_X|\ge 2$.

\smallskip
By Lemma~\ref{p1}, there exist closed subsets $X_1$ and $X_2$ of $X$ such that \[ X=X_1\cup X_2, \] each $X_i$ ($i=1,2$) is homeomorphic to a closed subspace of $\Sc(X)$, and the mapping \[ f:X_1\oplus X_2\to X \] is a closed two-to-one map. Since $\Sc(X)$ is Fr\'echet--Urysohn, each $X_i$ is Fr\'echet--Urysohn. Therefore, the topological sum $X_1\oplus X_2$ is Fr\'echet--Urysohn. Since closed finite-to-one images of Fr\'echet--Urysohn spaces are Fr\'echet--Urysohn, it follows that $X$ is Fr\'echet--Urysohn.

\smallskip
{\bf Case 2:} $|L_X|=1$.

\smallskip
Write $L_X=\{x\}$. By Theorem~\ref{sequential}, $X$ is sequential. Consequently, $x$ is the unique non-isolated point of $X$. Let $A\subset X$ be such that $x\in\overline{A}$. We shall find a sequence in $A$ converging to $x$. Choose \[ S=\{x\}\cup\{x_n:n\in\omega\}\in\Sc(X) \] such that $\lim S=x$. Define \[ B=\{S\cup\{y\}:y\in A\}\subset \Sc(X). \] Since $x\in\overline{A}$, it follows that $S\in\overline{B}$. Because $\Sc(X)$ is Fr\'echet--Urysohn, there exists a sequence \[ \{S\cup\{y_n\}\}_{n\in\omega}\subset B \] converging to $S$. We claim that $y_n\to x$ in $X$ as $n\rightarrow\infty$. Let $U$ be an arbitrary neighborhood of $x$. Since the sequence $S$ converges to $x$, we may write \[ S\setminus U=\{x_0,x_1,\ldots,x_k\}. \] Choose pairwise disjoint open sets $V_0,\ldots,V_k$ such that \[ x_i\in V_i,\qquad V_i\cap U=\varnothing \] for every $i\le k$. Then \[ \langle V_0,V_1,\ldots,V_k,U\rangle \] is a neighborhood of $S$ in $\Sc(X)$. Hence there exists $m\in\omega$ such that \[ S\cup\{y_n\}\in \langle V_0,V_1,\ldots,V_k,U\rangle \] for all $n>m$. We show that the sequence $\{y_n\}$ is eventually in $U$. Suppose not; then infinitely many terms of the sequence lie outside $U$. Since $\{y_n\}$ is not eventually in $U$ and \[ S\setminus U\subset \bigcup_{i=0}^{k}V_i, \] there exist $i_0\le k$ and a subsequence $\{y_{n_j}:j\in\omega\}$ contained in $V_{i_0}$. Let \[ W=V_{i_0}\setminus\{y_{n_j}:j\in\omega\}. \] Since every point of $V_{i_0}$ is isolated, we conclude that $W$ is open. Then \[ \langle V_0,\ldots,V_{i_0-1},W,V_{i_0+1},\ldots,V_k,U\rangle \] is a neighborhood of $S$, but \[ S\cup\{y_{n_j}\} \notin \langle V_0,\ldots,V_{i_0-1},W,V_{i_0+1},\ldots,V_k,U\rangle \] for every $j\in\omega$, contradicting the convergence of $S\cup\{y_n\}$ to $S$. Therefore, $y_n\to x$ as $n\rightarrow\infty$, and hence $X$ is Fr\'echet--Urysohn. \medskip

Finally, if $X$ contains a closed copy of the sequential fan $S_\omega$, then $\Sc(X)$ would contain a copy of $S_2$ by Theorem~\ref{t4}, contradicting the assumption that $\Sc(X)$ is Fr\'echet--Urysohn. Therefore, $X$ contains no closed copy of $S_\omega$. Since $X$ is Fr\'echet--Urysohn, it follows that $X$ is strongly Fr\'echet--Urysohn.
\end{proof}

The following lemma is a standard permanence property that we record for convenience; it follows from \cite[Theorem 3.7.2]{E1989}.

\begin{lemma}\label{l11}
Spaces with a countable $cs^*$-character are preserved by closed finite-to-one mappings.
\end{lemma}

The next lemma shows that a countable $cs^*$-character is also reflected by $\Sc$.

\begin{lemma}
If $\Sc(X)$ is a sequential space with a countable $cs^*$-character, then $X$ has a countable $cs^*$-character.
\end{lemma}

\begin{proof}
First suppose that $|L_X|\ge 2$. By Lemma~\ref{p1}, there exist closed subsets $X_1$ and $X_2$ of $X$ such that each $X_i$ is a closed subspace of $\Sc(X)$ and $X$ is a closed two-to-one image of the topological sum $X_1\oplus X_2$. Clearly, each $X_i$ has a countable $cs^*$-character. Since the class of spaces with a countable $cs^*$-character is preserved by topological sums and closed two-to-one mappings by Lemma~\ref{l11}, it follows that $X$ has a countable $cs^*$-character.

Now suppose that $|L_X|=1$, and write $L_X=\{x\}$. From Theorem~\ref{sequential} we know that $X$ is sequential, hence every point of $X\setminus\{x\}$ is isolated, and a network at such a point is automatically a $cs^{*}$-network. Now it suffices to prove that $X$ has a countable $cs^*$-character at the point $x$. Indeed, fix a convergent sequence \[ S=\{x\}\cup\{x_n:n\in\omega\}, \] and for each $n\in\omega$ let \[ S_n=\{x\}\cup\{x_i:i>n\}. \] For every $n\in\omega$, let \[ \mathcal{P}_n=\{\mathcal{P}_i(n): i\in\omega\} \] be a countable $cs^{*}$-network at $S_n$ in $\Sc(X)$. Put \[ \mathcal{Q}_n=\{\bigcup \mathcal{P}_i(n): i\in\omega\} \] and \[ \mathcal{Q}=\bigcup_{n\in\omega}\mathcal{Q}_n. \] Then $\mathcal{Q}$ is countable. Now it suffices to prove the following claim.

\smallskip
{\bf Claim:} $\mathcal{Q}$ is a countable $cs^{*}$-network at $x$.

\smallskip

Let $(y_j)_{j\in\omega}$ be a sequence converging to $x$, and let $U$ be an open neighborhood of $x$. Choose $n\in\omega$ such that $S_n\subset U$. For each $j\in\omega$, define \[ L_j=\{y_j\}\cup S_n . \] Then $L_j\to S_n$ as $j\rightarrow\infty$ in $\Sc(X)$, and $S_n\in U^{+}$. Since $\mathcal{P}_n$ is a $cs^{*}$-network at $S_n$ in $\Sc(X)$, there exists $\mathcal{P}_{i_0}(n)\in\mathcal{P}_n$ such that $\mathcal{P}_{i_0}(n)\subset U^{+}$ and a subsequence $\{L_{m_{j}}\}_{j\in\omega}$ of the sequence $\{L_j\}_{j\in\omega}$ is eventually in $\mathcal{P}_{i_0}(n)$. Consequently, $\bigcup\mathcal{P}_{i_0}(n)\subset U$ contains infinitely many members of the sequence $\{L_j\}_{j\in\omega}$. Therefore, $\{y_j\}_{j\in\omega}$ meets $\bigcup\mathcal{P}_{i_0}(n)$ infinitely often. This proves that $\mathcal{Q}$ is a countable $cs^{*}$-network at $x$.
\end{proof}

Combining the preceding results, we obtain the following characterization of first-countability of $\Sc(X)$.

\begin{theorem}
The hyperspace $\Sc(X)$ is a Fr\'echet--Urysohn space with an $\omega^\omega$-base if and only if $\Sc(X)$ is first-countable.
\end{theorem}

\begin{proof}
The sufficiency is obvious. It remains to prove the necessity. Since $\Sc(X)$ is Fr\'echet--Urysohn, it follows from Theorem~\ref{t5} that $X$ is strongly Fr\'echet--Urysohn. Moreover, it follows from \cite{B2017} that $X$ has a countable $cs^*$-network at each point because $X$ has an $\omega^\omega$-base by Theorem~\ref{t2}. Hence $X$ is first-countable by \cite[Proposition 1]{B2004}, therefore $\Sc(X)$ is first-countable by Theorem~\ref{t1}.
\end{proof}

It is well known that a space $X$ is weakly first-countable if and only if $X$ is sequential and $sn$-first-countable. Weak first-countability is likewise reflected by $\Sc$, as the following theorem shows.

\begin{theorem}\label{weakly-first-countable}
If $\Sc(X)$ is weakly first-countable, then $X$ is weakly first-countable.
\end{theorem}

\begin{proof} We show that every point of $X$ has a countable $sn$-network. Since $|L_X|\geq 1$, let $x$ denote a point of $L_X$. For every $y\in X\setminus\{x\}$, there exist a convergent sequence \[ S=\{x\}\cup\{x_n:n\in\omega\} \] with $\lim S=x$ and an open neighborhood $U$ of $y$ such that $S\cap \overline{U}=\varnothing$. By \cite[Lemma 1.1]{GO2015}, $\overline{U}$ is homeomorphic to a closed subspace of $\Sc(X)$, hence $\overline{U}$ is weakly first-countable. Consequently, $y$ has a countable $sn$-network in $X$. It remains to show that $x$ has a countable $sn$-network. For each $n\in\omega$, let \[ S_n=\{x\}\cup\{x_i:i\ge n\}. \] Since $\Sc(X)$ is weakly first-countable, there exists a countable $sn$-network at $S_n$, say \[ \mathcal{P}_n=\{\mathcal{P}_i(n):i\in\omega\}. \] For each $n\in\omega$, define \[ \mathcal{Q}_n=\{\bigcup\mathcal{P}_i(n):i\in\omega\}, \] and let \[ \mathcal{Q}=\bigcup_{n\in\omega}\mathcal{Q}_n. \] Then $\mathcal{Q}$ is countable. Now it suffices to prove the following claim.

\smallskip
\textbf{Claim.} $\mathcal{Q}$ is a countable $sn$-network at $x$.

\smallskip Let $V$ be an open neighborhood of $x$. Since $x_n\to x$ as $n\rightarrow\infty$, there exists $n\in\omega$ such that $S_n\subset V$. Fix arbitrary $m\ge n$ and $i\in\omega$ such that $\mathcal{P}_i(m)\subset V^{+}$. Clearly, we have $\bigcup\mathcal{P}_i(m)\subset V.$ Since $\mathcal{P}_i(m)$ is a sequential neighborhood of $S_m$ in $\Sc(X)$, we conclude that every sequence converging to $x$ is eventually contained in $\bigcup \mathcal{P}_i(m)$. Indeed, let $\{y_j:j\in\omega\}$ be a sequence converging to $x$ and define \[ T_j=S_m\cup\{y_j\}. \] Since $y_j\to x$ as $j\rightarrow\infty$, we have $T_j\to S_m$ in $\Sc(X)$. Therefore, because $\mathcal{P}_i(m)$ is a sequential neighborhood of $S_m$, the sequence $\{T_j:j\in\omega\}$ is eventually contained in $\mathcal{P}_i(m)$. It follows that $\{y_j:j\in\omega\}$ is eventually contained in $\cup\mathcal{P}_i(m)$.

Hence every member of $\mathcal{Q}$ is a sequential neighborhood of $x$. Thus $\mathcal{Q}$ is a countable $sn$-network at $x$. Then every point of $X$ has a countable $sn$-network, that is, $X$ is $sn$-first-countable. By Theorem~\ref{sequential}, $X$ is sequential. Since every sequential $sn$-first-countable space is weakly first-countable, it follows that $X$ is weakly first-countable.

\end{proof}

The converse of the previous theorem fails, as the following example shows.

\begin{example}\label{example}
There exists a weakly first-countable space $S_2$ such that $\Sc(S_2)$ is not weakly first-countable.
\end{example}

\begin{proof}
Let $S_2$ be the Arens space. Then $\Sc(S_2)$ contains a closed copy of $S_\omega$ by Theorem~\ref{t3}. Since $S_\omega$ is not weakly first-countable, $\Sc(S_2)$ is not weakly first-countable.
\end{proof}

\section{The generalized metric properties of $\mathcal{S}_c(X)$}\label{sec:gen}

In this final section we turn to monotone normality, stratifiability, metrizability, the $\aleph$-space property and symmetrizability. The following embedding lemma is the key tool.

\begin{lemma}\label{map}
Let $S_1$ be a convergent sequence, $A$ be a closed subset of $X$ with $A\cap S_1=\emptyset$, $S_1=C\cup S$, where $S, C$ are non-trivial convergent sequences with $S\cap C = \lim S_1$. Define $f: C\times A\to \Sc(X)$ by $f(c, x)=\{c, x\}\cup S$; then $f$ is an embedding map.
\end{lemma}

\begin{proof}
It is clear that $f$ is well defined and injective. We first prove that $f$ is continuous. Indeed, let $x\in C$, $y\in A$, and let $U_1, \dots, U_n$ be pairwise disjoint open subsets of $X$ for some $n\geq 2$ such that $S\cup\{x, y\}\in \langle\mathcal{U}\rangle=\langle U_1,\dots, U_n\rangle$, where we may assume $x\in U_1$ and $y\in U_2$. Then $f(U_1\times U_2)\subset \langle U_1, U_2,\dots, U_n\rangle$. Hence $f$ is continuous. Next we prove that $h=f^{-1}|_{f(C\times A)}$ is continuous from $f(C\times A)$ to $C\times A$.

Fix arbitrary $S\cup \{x, y\}\in f(C\times A)$, and let $U_1$ and $U_2$ be open neighborhoods of $x$ and $y$ in $X$ respectively such that $U_1\cap U_2=\emptyset$ and $\overline{U}_2\cap S=\emptyset$. If $x\neq \lim C$, then we can pick open subsets $V_1, V_2$ in $X$ with $x\in V_1\subset U_1$, $y\in V_2\subset U_2$ such that $S\cap (\overline{V_1\cup V_2})=\emptyset$. Put $U=X\setminus (\overline{V_1\cup V_2})$. Then $W=\langle U, V_1, V_2\rangle$ is an open neighborhood of $S\cup\{x, y\}$ in $\Sc(X)$. It is easy to check that $f^{-1}(W\cap f(C\times A))=(V_1\times V_2)\cap (C\times A)$. If $x=\lim C$, then pick open subsets $V_1, V_2$ in $X$ such that $x\in V_{1}\subset \overline{V_{1}}\subset U_1$, $y\in V_2\subset \overline{V_2}\subset U_2$. Now put $U=X\setminus (\overline{V_1\cup V_2}\cup A\cup C)$; then $W=\langle U, V_1, V_2\rangle$ is an open neighborhood of $S\cup \{x, y\}$. We conclude that $f^{-1}(f(C\times A)\cap W)=V_1\times V_2$. Indeed, pick arbitrary $\mathbf{z}\in f^{-1}(f(C\times A)\cap W)$. Then there exists $L\in f(C\times A)\cap W$ such that $\mathbf{z}=f^{-1}(L)$. Assume that $L=S\cup\{d, a\}$, where $d\in C$ and $a\in A$. Clearly, $d\in V_{1}$ or $d\in U$. However, $U\cap C=\emptyset$, hence $d\in V_{1}$.
Therefore, $\mathbf{z}\in V_{1}\times V_{2}$.
Then $f^{-1}$ is continuous.

Therefore, $f$ is an embedding from $C\times A$ into $\Sc(X)$.
\end{proof}

Using the embedding lemma, we prove that monotone normality of $\Sc(X)$ forces $X$ to be stratifiable whenever $X$ has at least two limit points.

\begin{theorem}\label{stratifiable}
Suppose that $\Sc(X)$ is monotonically normal and $|L_X|\geq 2$; then $X$ is stratifiable.
\end{theorem}

\begin{proof}
Let $C_1, C_2$ be two convergent sequences such that $\lim C_1\neq \lim C_2$. Without loss of generality, we may assume that $C_1\cap C_2=\emptyset$. Let $U_1, U_2$ be two open subsets in $X$ with $C_i\subset U_i$ $(i\in\{1, 2\})$ and $\overline{U}_1\cap \overline{U}_2=\emptyset$. For any $i\in\{1, 2\}$, put $A_i=X\setminus U_i$; then each $A_i$ is closed in $X$ and $X=A_1\cup A_2$. By Lemma~\ref{map}, there exist two non-trivial convergent sequences $C_{3}$ and $C_{4}$ such that the following conditions hold:

\smallskip
(1) $\lim C_{3}=\lim C_{1}$ and $\lim C_{4}=\lim C_{2}$;

\smallskip
(2) $C_{3}\times A_{2}$ and $C_{4}\times A_{1}$ are homeomorphic to subspaces of $\Sc(X)$.

Therefore, $C_{3}\times A_{2}$ and $C_{4}\times A_{1}$ are monotonically normal. Then, each $A_i$ is stratifiable by \cite[Theorem 5.22]{G1984}. Hence $X=A_1\cup A_2$ is stratifiable.

\end{proof}

The case of a single limit point, as well as the converse direction, remain open.

\begin{question}
Suppose that $\Sc(X)$ is monotonically normal and $|L_X|=1$; is $X$ stratifiable?
\end{question}

\begin{question}
Suppose $|L_X|\geq 2$ and $\Sc(X)$ is monotonically normal; is $\Sc(X)$ stratifiable?
\end{question}

We next give a metrizability theorem for $\Sc(X)$. Recall that a space $X$ is called a La\v{s}nev space if it is the closed image of a metric space; it is well known that $X$ is a La\v{s}nev space if and only if $X$ is a Fr\'echet--Urysohn space with a $\sigma$-compact-finite $k$-network, if and only if $X$ is a Fr\'echet--Urysohn space with a $\sigma$-compact-finite $wcs$-network, see \cite{L1992}.

\begin{theorem}\label{metrizable}
The following conditions are equivalent:
\begin{enumerate}
\item $\mathcal{K}(X)$ is metrizable;
\item $\Sc(X)$ is metrizable;
\item $\Sc(X)$ is a La\v{s}nev space;
\item $X$ is metrizable.
\end{enumerate}
\end{theorem}

\begin{proof} The implications $(4)\Rightarrow(1)\Rightarrow(2)\Rightarrow(3)$ are clear. It remains to prove $(3)\Rightarrow(4)$. Since every La\v{s}nev space is Fr\'echet--Urysohn, $\Sc(X)$ is Fr\'echet--Urysohn. By Theorem~\ref{t5}, $X$ is strongly Fr\'echet--Urysohn. In particular, $X$ is sequential. We first show that $X$ has a $\sigma$-compact-finite $wcs$-network. We divide the proof into the following two cases.

\smallskip
{\bf Case 1:} $|L_X|\ge 2$.

By Lemma~\ref{p1}, there exist closed subsets $X_1$ and $X_2$ of $X$ such that \[ X=X_1\cup X_2, \] each $X_i$ is homeomorphic to a closed subspace of $\Sc(X)$, and the natural map \[ f:X_1\oplus X_2\to X \] is a closed two-to-one map. Since $\Sc(X)$ is a La\v{s}nev space, each $X_i$ has a $\sigma$-compact-finite $wcs$-network. Therefore, the topological sum $X_1\oplus X_2$ has a $\sigma$-compact-finite $wcs$-network. Since this property is preserved by closed finite-to-one mappings, $X$ also has a $\sigma$-compact-finite $wcs$-network.

\smallskip
{\bf Case 2:} $|L_X|=1$.

Let $L_X=\{x\}$. Since $\Sc(X)$ has the point-$G_\delta$ property, so does $X$. Choose open sets $\{V_n:n\in\mathbb N\}$ such that \[ \{x\}=\bigcap_{n\in\mathbb N}V_n. \] By Lemma~\ref{closed-subset}, each set $X\setminus V_n$ is closed and homeomorphic to a closed subspace of $\Sc(X)$. Hence $X\setminus V_n$ has a $\sigma$-compact-finite $wcs$-network $\mathcal P_n$. It follows easily that \[ \bigcup_{n\in\mathbb N}\mathcal P_n \] is a $\sigma$-compact-finite $wcs$-network for $X\setminus\{x\}$. Fix \[ S=\{x\}\cup\{x_n:n\in\mathbb N\}\in\Sc(X) \] with $\lim S=x$, and for each $i\in\mathbb N$ let \[ S_i=\{x\}\cup\{x_n:n\ge i\}. \] Let $\mathcal Q_i=\{Q_k(i):k\in\mathbb N\}$ be a countable $wcs$-network at $S_i$ in $\Sc(X)$, and define \[ \mathcal Q=\Bigl\{\bigcup Q_k(i): i,k\in\mathbb N\Bigr\}. \] We claim that $\mathcal Q$ is a countable $wcs$-network at $x$. Let $\{y_n:n\in\mathbb N\}$ be a sequence converging to $x$, and let $U$ be an open neighborhood of $x$. Choose $i_0$ such that $S_{i_0}\subset U$. Then \[ S_{i_0}\in U^+. \] For each $n\in\mathbb N$, let \[ T_n=S_{i_0}\cup\{y_n\}. \] Then $T_n\to S_{i_0}$ as $n\rightarrow\infty$ in $\Sc(X)$. Since $\mathcal Q_{i_0}$ is a $wcs$-network at $S_{i_0}$, there exists $k_0$ such that \[ Q_{k_0}(i_0)\subset U^+ \] and $\{T_n:n\in\mathbb N\}$ is frequently in $Q_{k_0}(i_0)$. Consequently, \[ T_n\subset \bigcup Q_{k_0}(i_0)\subset U \] for infinitely many $n$. Hence $\{y_n:n\in\mathbb N\}$ is frequently in $\bigcup Q_{k_0}(i_0)$, proving that $\mathcal Q$ is a countable $wcs$-network at $x$. Therefore, \[ \mathcal Q\cup\bigcup_{n\in\mathbb N}\mathcal P_n \] is a $\sigma$-compact-finite $wcs$-network for $X$.

\medskip Since $X$ is strongly Fr\'echet--Urysohn, it follows from \cite{L1992} that $X$ is metrizable.
\end{proof}

The next theorem concerns point-countable bases and weak bases.

\begin{theorem}\label{t6}
The following conditions are equivalent for a space $X$:
\begin{enumerate}
\item $(\Sc(X),\tau_V)$ has a point-countable weak base;
\item $(\Sc(X),\tau_V)$ has a point-countable base;
\item $(\mathcal{K}(X),\tau_V)$ has a point-countable weak base;
\item $(\mathcal{K}(X),\tau_V)$ has a point-countable base;
\item $X$ has a point-countable base.
\end{enumerate}
\end{theorem}

\begin{proof}
The implications $(4)\Rightarrow(2)\Rightarrow(1)$ are obvious. By \cite[Theorem 3.11]{LSL2021}, \[ (4)\Rightarrow(3)\Rightarrow(5)\Rightarrow(4). \] Thus, it suffices to prove $(1)\Rightarrow(5)$. Assume that $(\Sc(X),\tau_V)$ has a point-countable weak base. By Theorem~\ref{weakly-first-countable}, $X$ is weakly first-countable. We first show that $X$ has a point-countable $cs^{*}$-network.

Suppose that $|L_X|\ge 2$. By Lemma~\ref{p1}, $X$ is a closed two-to-one image of the topological sum $X_1\oplus X_2$, where each $X_i$ is a closed subspace of $X$ with a point-countable $cs$-network. Now it is easily verified that $X$ has a point-countable $cs$-network, hence $X$ has a point-countable $cs^{*}$-network.

Now assume that $|L_X|=1$, and write $L_X=\{x\}$. Since $X$ is sequential, $x$ is the unique non-isolated point of $X$. Let \[ \mathcal{P}=\{P_n:n\in\omega\} \] be a countable weak base at $x$. First of all, we claim that each $P_n$ is open.

Indeed, fix an arbitrary $P_{n}$. Since $X$ is sequential, it is enough to show that $P_n$ is sequentially open. Let $(y_m)_{m\in\omega}$ be a non-trivial sequence converging to a point of $P_n$. Since $x$ is the only non-isolated point of $X$, it follows that $y_m\to x$ as $m\rightarrow\infty$. As $P_n$ belongs to a weak base at $x$, the sequence $(y_m)$ is eventually contained in $P_n$. Therefore, $P_n$ is sequentially open, and hence open.

Consequently, $X$ is first-countable at $x$. Since all other points are isolated, $X$ is metrizable. Therefore, $X$ has a point-countable $cs^{*}$-network.

Since $X$ is weakly first-countable, it follows that each compact subset of it is sequentially compact, hence $X$ has a point-countable $k$-network by \cite[Lemma 2.1.6]{LS}. Furthermore, $X$ contains no closed copy of $S_2$. Indeed, if $X$ contained a closed copy of $S_2$, then $\Sc(X)$ would contain a closed copy of $S_\omega$ by Theorem~\ref{t3}, which is impossible because $\Sc(X)$ is weakly first-countable. Hence $X$ is Fr\'echet--Urysohn by (1) of \cite[Corollary 2.1.9]{LS}, and then $X$ contains no closed copy of $S_\omega$ by Theorem~\ref{t4}. Thus $X$ is first-countable by (3) of \cite[Corollary 2.1.9]{LS}. It follows that $X$ is a first-countable space with a point-countable $k$-network. Therefore, $X$ has a point-countable base by \cite[Corollary 2.1.7]{LS}.

\end{proof}

The following theorem gives a characterize when $\Sc(X)$ is an $\aleph$-space.

\begin{theorem}\label{t7}
The following conditions are equivalent:
\begin{enumerate}
\item $\mathcal{K}(X)$ is an $\aleph$-space;
\item $\Sc(X)$ is an $\aleph$-space;
\item $X$ is an $\aleph$-space.
\end{enumerate}
\end{theorem}

\begin{proof}
The equivalence $(1)\Leftrightarrow(3)$ is well known, see \cite{M1951}. The implication $(1)\Rightarrow(2)$ is obvious. It remains to prove $(2)\Rightarrow(3)$. Assume that $\Sc(X)$ is an $\aleph$-space. Then $X$ is a $\sigma$-space by \cite{CLL2026}. Let \[ \mathcal{R}=\bigcup_{n\in\omega}\mathcal{R}_n \] be a $\sigma$-locally-finite network of $X$.

First suppose that $|L_X|\ge 2$. By Lemma~\ref{p1}, there exist closed subsets $X_1$ and $X_2$ of $X$ such that each $X_i$ is an $\aleph$-space and $X$ is a closed image of the topological sum $X_1\oplus X_2$. Since the class of $\aleph$-spaces is preserved by topological sums and perfect mappings, it follows that $X$ is an $\aleph$-space.

Now suppose that $|L_X|=1$, and write $L_X=\{x\}$. Fix a convergent sequence \[ S=\{x\}\cup\{x_n:n\in\omega\}, \] and for each $n\in\omega$ let \[ S_n=\{x\}\cup\{x_i:i>n\}. \] For every $n\in\omega$, let \[ \mathcal{P}_n=\{\mathcal{P}_i(n): i\in\omega\} \] be a countable $cs^{*}$-network at $S_n$ in $\Sc(X)$. Put \[ \mathcal{Q}_n=\{\bigcup \mathcal{P}_i(n): i\in\omega\} \] and \[ \mathcal{Q}=\bigcup_{n\in\omega}\mathcal{Q}_n. \] Then $\mathcal{Q}$ is countable. Next we shall prove the following claim.

\medskip

\noindent \textbf{Claim.} $\mathcal{Q}$ is a countable $cs^{*}$-network at $x$.

\medskip

Let $(y_j)_{j\in\omega}$ be a sequence converging to $x$, and let $U$ be an open neighborhood of $x$. Choose $n\in\omega$ such that $S_n\subset U$. For each $j\in\omega$, define \[ L_j=\{y_j\}\cup S_n . \] Then $L_j\to S_n$ as $j\rightarrow\infty$ in $\Sc(X)$, and $S_n\in U^{+}$. Since $\mathcal{P}_n$ is a $cs^{*}$-network at $S_n$, there exists \[ \mathcal{P}_{i_0}(n)\in\mathcal{P}_n \] such that $\mathcal{P}_{i_0}(n)\subset U^{+}$ and the sequence $(L_j)_{j\in\omega}$ is frequently in $\mathcal{P}_{i_0}(n)$. Consequently, \[ \bigcup\mathcal{P}_{i_0}(n)\subset U \] contains infinitely many members of the sequence $(L_j)_{j\in\omega}$. Therefore, \[ \{y_j:j\in\omega\} \] meets $\bigcup\mathcal{P}_{i_0}(n)$ infinitely often. This proves that $\mathcal{Q}$ is a countable $cs^{*}$-network at $x$.

Since every point of $X\setminus\{x\}$ is isolated, a network at such a point is automatically a $cs^{*}$-network. Therefore, \[ \mathcal{N}=\mathcal{R}\cup\mathcal{Q} \] is a $\sigma$-locally-finite $cs^{*}$-network for $X$. Hence $X$ is an $\aleph$-space. Thus $(2)\Rightarrow(3)$. The proof is completed.

\end{proof}

As a consequence, we obtain the following.

\begin{corollary}
If $\Sc(X)$ is $g$-metrizable, then $\Sc(X)$ and $X$ are metrizable.
\end{corollary}

\begin{proof}
By Theorem~\ref{t6}, both $\Sc(X)$ and $X$ have point-countable bases, hence both are first-countable. Moreover, $X$ is an $\aleph$-space by Theorem~\ref{t7}. Then $\Sc(X)$ and $X$ are metrizable by \cite[Theorem 1.13]{Swi}.
\end{proof}

It is well known that $X$ is semi-metrizable if and only if $X$ is first-countable and semi-stratifiable \cite[Theorem 9.8]{G1984}, if and only if $X$ is first-countable and symmetrizable \cite[Theorem 9.6]{G1984}. Hence it is natural to consider the following question.

\begin{question}\label{qqqq}
For a space $X$, are the following statements (1) and (2) equivalent:

\smallskip
(1) $\Sc(X)$ is semi-metrizable;

\smallskip
(2) $X$ is semi-metrizable.
\end{question}

Indeed, (1) $\Rightarrow$ (2) in Question~\ref{qqqq} is positive by the following Theorem~\ref{symmetrizable}, Corollary~\ref{ccccc} and \cite[Theorem 9.6]{G1984}. However, the implication (2) $\Rightarrow$ (1) is negative. In order to give a counterexample, we give a lemma.

\begin{lemma}\label{lem:closed-gdelta}
Every closed subset of a semi-metrizable space is a
$G_\delta$-set.
\end{lemma}

\begin{proof}
Let $\rho$ be a semi-metric on $Z$, and let $F$ be closed
in $Z$. For each $n\geq 1$, put
$V_n=\bigcup_{x\in F}\operatorname{int}_Z B_\rho(x,1/n).$
Since each ball is a neighborhood of its center, $F\subseteq
V_n$ for every $n$. Conversely, if $z\notin F$, there is
an $n\geq 1$ such that
$B_\rho(z,1/n)\subseteq Z\setminus F$. Hence
$\rho(z,x)\geq 1/n$ for every $x\in F$. By symmetry,
$z\notin B_\rho(x,1/n)$ for every $x\in F$, and therefore
$z\notin V_n$. Thus $F=\bigcap_{n\geq 1}V_n$.
\end{proof}

The following theorem is a counterexample of (2) $\Rightarrow$ (1) in Question~\ref{qqqq}.

\begin{theorem}\label{ttttt}
There exists a Hausdorff semi-metrizable space $X$ such
that $\Sc(X)\ne\varnothing$ but $\Sc(X)$, endowed with
the Vietoris topology, is not semi-metrizable.
\end{theorem}

\begin{proof}
Let $K=\{1/m:m\geq 1\}$, and let $X$ be the real line with
the $K$-topology. At every nonzero point the local base is
the usual Euclidean one, while a local base at $0$ is given
by the sets
$(-\varepsilon,\varepsilon)\setminus K$, where $\varepsilon>0.$
This topology is finer than the Euclidean topology, so $X$
is Hausdorff. The set $K$ is closed in $X$: the point $0$
has a neighborhood disjoint from $K$, and every other point
outside $K$ has a Euclidean neighborhood disjoint from $K$.

Define $d\colon X\times X\to[0,\infty)$ by
$d(x,y)=|x-y|+
\begin{cases}
1, & \text{if }x=0,\ y\in K\text{ or }y=0,\ x\in K,\\
0, & \text{otherwise}.
\end{cases}$
The function $d$ is symmetric and vanishes precisely on the
diagonal. For $0<r<1$,
$B_d(0,r)=(-r,r)\setminus K,$
and for $x\ne 0$ and $0<r<|x|$,
$B_d(x,r)=(x-r,x+r).$
These balls give the prescribed local bases. Thus $X$ is
semi-metrizable. Moreover,
$C=\{0\}\cup\{-1/m:m\geq 1\}$
belongs to $\Sc(X)$, because $-1/m\to 0$ as $m\rightarrow\infty$ in $X$.

Now consider the subset
$\mathcal A=\{S\in\Sc(X):S\cap K\ne\varnothing\}.$
Its complement is the Vietoris open set
$\langle X\setminus K\rangle$, so $\mathcal A$ is closed.
We show that $\mathcal A$ is not a $G_\delta$-set.

Let $(\mathcal O_n)_{n\geq 1}$ be any sequence of open
subsets of $\Sc(X)$ containing $\mathcal A$. We construct
distinct positive points $y_n\notin K$ and basic open sets
$\mathcal B_n=\langle U_{n,1},\ldots,U_{n,r_n}\rangle
\subseteq \mathcal O_n.$
Write $P_0=C$ and, at each stage, let
$P_n=C\cup\{y_1,\ldots,y_n\}$ and
$G_n=\bigcup_{j=1}^{r_n}U_{n,j}.$
The construction will ensure that $P_n\in\mathcal B_n$,
$y_n<1/n$, and $y_n\in G_i$ whenever $i<n$.

Suppose that the first $n-1$ stages have been completed.
Because $C\subseteq P_i\subseteq G_i$ for every $i<n$,
the set
$W_n=\bigl((-1/n,1/n)\setminus K\bigr)
       \cap\bigcap_{i<n}G_i$
is an open neighborhood of $0$, where the empty intersection
for $n=1$ is understood to be $X$. Choose
$0<\delta_n<1/n$ such that
$(-\delta_n,\delta_n)\setminus K\subseteq W_n,$
and choose $k_n\in K\cap(0,\delta_n)$. The set
$P_{n-1}\cup\{k_n\}$ belongs to $\Sc(X)$, since it is
obtained from $C$ by adding finitely many points other than
$0$. It meets $K$, so it belongs to $\mathcal A$.
Consequently, there is a basic Vietoris neighborhood
$P_{n-1}\cup\{k_n\}\in
\mathcal B_n=\langle U_{n,1},\ldots,U_{n,r_n}\rangle
\subseteq\mathcal O_n.$

The intersection of those $U_{n,j}$ that contain $k_n$
contains a Euclidean interval about $k_n$, since $k_n\ne 0$.
Intersecting that interval with $(0,\delta_n)$, we can
choose a point $y_n$ outside $K$ and distinct from
$y_1,\ldots,y_{n-1}$. Then $y_n\in W_n$, so $y_n<1/n$
and $y_n\in G_i$ for $i<n$. Moreover, replacing $k_n$
by $y_n$ preserves membership in $\mathcal B_n$:
the point $y_n$ belongs to every $U_{n,j}$ that contains
$k_n$, and every other $U_{n,j}$ already meets
$P_{n-1}$. Also, $P_{n-1}\subseteq G_n$ and $y_n\in G_n$.
Thus $P_n\in\mathcal B_n$, completing the induction.

Set
$S=C\cup\{y_n:n\geq 1\}.$
Since $0<y_n<1/n$ and $y_n\notin K$, we have $y_n\to 0$
in the $K$-topology. Hence it is easy to see that
$S\in\Sc(X)$. By construction, $S\cap K=\varnothing$.

For each $n$, the subset $P_n\subseteq S$ meets every
$U_{n,j}$, because $P_n\in\mathcal B_n$. Furthermore,
$P_n\subseteq G_n$, and every point $y_m$ with $m>n$
belongs to $G_n$. Thus $S\subseteq G_n$, which yields
$S\in\mathcal B_n\subseteq\mathcal O_n$. Therefore
$S\in\left(\bigcap_{n\geq 1}\mathcal O_n\right)
       \setminus\mathcal A.$
Since the sequence $(\mathcal O_n)_{n\geq 1}$ is arbitrary,
$\mathcal A$ is not a $G_\delta$-set. By
Lemma~\ref{lem:closed-gdelta}, $\Sc(X)$ is not
semi-metrizable.
\end{proof}

The following lemma, whose proof is included for completeness, is needed for the symmetrizability result.

\begin{lemma}\label{l12}
The union of two closed symmetrizable subspaces is symmetrizable.
\end{lemma}

\begin{proof}
Let $S$ be a topological space, and suppose $S = A \cup B$, where $A$ and $B$ are closed subspaces of $S$, and both $A$ and $B$ are symmetrizable under their respective subspace topologies.

By the symmetrizability assumption, there exist symmetric functions
$d_A: A \times A \to [0, +\infty)$ and $d_B: B \times B \to [0, +\infty)$ that induce the subspace topologies on $A$ and $B$ respectively.

We define the global symmetric function $d: S \times S \to [0, +\infty)$ on the entire union as follows, which is free of any ambiguity:
\[
d(x, y) =
\begin{cases}
\min\{ d_A(x, y), d_B(x, y), 1 \} & \text{if } x, y \in A\cap B, \\
\min\{ d_A(x, y), 1 \} & \text{if } x, y \in A\setminus B, \\
\min\{ d_B(x, y), 1 \} & \text{if } x, y \in B\setminus A, \\
1 & \text{otherwise}.
\end{cases}
\]
It is easy to see that $d$ is a valid symmetric function.
We now prove the open set equivalence condition in two directions:

\paragraph{Direction 1: If $U \subseteq S$ is open in $S$, then for every $x \in U$, there exists $\varepsilon > 0$ such that $B_d(x, \varepsilon) \subseteq U$.}
We split the argument by the position of the point $x$:
\begin{enumerate}
    \item Case 1: $x \in A \setminus B$ or $x \in B \setminus A$. Without loss of generality, we may assume that $x \in A \setminus B$. Since $B$ is closed in $S$, the complement $S \setminus B = A \setminus B$ is open in $S$. The intersection $U \cap (A \setminus B)$ is therefore open in $A$. By the symmetrizability of $A$, there exists $\varepsilon_0 \in (0, 1)$ such that $B_{d_A}(x, \varepsilon_0) \subseteq U \cap (A \setminus B)$. Take $\varepsilon = \varepsilon_0$: any point $y \in B_d(x, \varepsilon)$ satisfies $d(x, y) < \varepsilon < 1$, which cannot fall into $B \setminus A$ (since cross-set distance is exactly $1$). All such points lie in $A$, and satisfy $d_A(x, y) < \varepsilon_0$, so $y \in B_{d_A}(x, \varepsilon_0) \subseteq U$. Hence $B_d(x, \varepsilon) \subseteq U$.

         \item Case 2: $x \in A \cap B$. The intersection $U \cap A$ is open in $A$, and $U \cap B$ is open in $B$. By symmetrizability, there exists $\varepsilon_1 \in (0, 1)$ such that $B_{d_A}(x, \varepsilon_1) \subseteq U \cap A$, and there exists $\varepsilon_2 \in (0, 1)$ such that $B_{d_B}(x, \varepsilon_2) \subseteq U \cap B$. Set $\varepsilon = \min(\varepsilon_1, \varepsilon_2)$. For any $y \in B_d(x, \varepsilon)$, we have $d(x, y) < \varepsilon < 1$, so $y\in A\cap B$, which shows that $d_A(x, y)=d(x, y)$ or $d_B(x, y)=d(x, y)$. Hence we may assume that $d_A(x, y)=d(x, y)$; then $y\in B_{d_A}(x, \varepsilon)\subset B_{d_A}(x, \varepsilon_1) \subseteq U \cap A\subset U$.
    Thus $B_d(x, \varepsilon) \subseteq U$.
\end{enumerate}
This completes the forward direction.

\paragraph{Direction 2: If $U \subseteq S$ satisfies that for every $x \in U$, there exists $\varepsilon > 0$ such that $B_d(x, \varepsilon) \subseteq U$, then $U$ is open in $S$.}
It suffices to show that $U \cap A$ is open in $A$ and $U \cap B$ is open in $B$:
\begin{enumerate}
\item For any $x \in U \cap A$, by assumption there exists $\varepsilon > 0$ with $B_d(x, \varepsilon) \subseteq U$. Let $\varepsilon' = \min(\varepsilon, 1)$. The open ball in the subspace $A$ satisfies $B_{d_A}(x, \varepsilon') \subseteq B_d(x, \varepsilon') \cap A \subseteq B_d(x, \varepsilon) \cap A \subseteq U \cap A$. By the symmetrizability of $A$, $U \cap A$ is open in $A$.
    \item By identical reasoning, $U \cap B$ is open in $B$.
\end{enumerate}
Therefore, $U$ is open in $S$.

Both directions of the open set equivalence are fully verified. The symmetric function $d$ satisfies all requirements for a symmetrizable space, so $S = A \cup B$ is symmetrizable.
\end{proof}

The following theorem shows that the symmetrizability is likewise reflected from $\Sc$ to $X$.

\begin{theorem}\label{symmetrizable}
If $\Sc(X)$ is symmetrizable, then $X$ is symmetrizable.
\end{theorem}

\begin{proof} Since $\Sc(X)$ is symmetrizable, it is weakly first-countable by \cite{Vel}. From Theorem~\ref{weakly-first-countable}, it follows that $X$ is weakly first-countable. We divide the proof into the following two cases.

\medskip

\textbf{Case 1.} $|L_X|\ge 2$.

Choose distinct points $x,y\in L_X$. Since $X$ is Hausdorff, there exist disjoint open subsets $U_1$ and $U_2$ of $X$ such that $x\in U_1$ and $y\in U_2$. Let \[ X_1=X\setminus U_1 \qquad\text{and}\qquad X_2=X\setminus U_2. \] Then $X_1$ and $X_2$ are closed subsets of $X$. By \cite[Lemma 2.1]{GO2015}, $X_1$ and $X_2$ are homeomorphic to closed subspaces of $\Sc(X)$. Since symmetrizability is hereditary with respect to closed subspaces, both $X_1$ and $X_2$ are symmetrizable. Since \[ X=X_1\cup X_2, \] it follows that $X$ is symmetrizable by Lemma~\ref{l12}.

\medskip

\noindent \textbf{Case 2.} $|L_X|=1$. Let $L_X=\{x\}$. Since $X$ is sequential, every point of $X\setminus\{x\}$ is isolated. Let \[ \{P_n:n\in\omega\} \] be a countable weak base at $x$. Because $x$ is the only non-isolated point of $X$, each $P_n$ is open in $X$. Therefore, $\{P_n:n\in\omega\}$ is a countable local base at $x$. Since every point of $X\setminus\{x\}$ is isolated, it follows that $X$ is first-countable. A first-countable space having exactly one non-isolated point is metrizable. Consequently, $X$ is metrizable and hence symmetrizable.
Therefore, in all cases, $X$ is symmetrizable.

\end{proof}

We conclude with a corollary relating semi-metrizability and symmetrizability.

\begin{corollary}\label{ccccc}
Let $X$ have the point-$G_\delta$ property. Then $\Sc(X)$ is semi-metrizable if and only if $\Sc(X)$ is symmetrizable.
\end{corollary}

\begin{proof} The necessity is obvious. It suffices to prove the sufficiency. By Theorem~\ref{symmetrizable}, $X$ is symmetrizable. We claim that $X$ contains no closed copy of $S_2$. Indeed, if $X$ contained a closed copy of $S_2$, then $\Sc(X)$ would contain a closed copy of $S_\omega$ by Theorem~\ref{t3}, which is impossible because $\Sc(X)$ is weakly first-countable since it is symmetrizable. Since $X$ is symmetrizable and has the point-$G_\delta$ property, every point of $\Sc(X)$ is a $G_\delta$-set by \cite[Theorem 2.7]{CLL2026}. Moreover, $X$ is sequential since $X$ is symmetrizable, and $X$ contains no closed copy of $S_2$, hence $X$ is Fr\'echet--Urysohn. By \cite[Theorem 9.6]{G1984}, $X$ is semi-metrizable. It follows that $\Sc(X)$ is first-countable by Theorem~\ref{t1}, and hence $\Sc(X)$ is semi-metrizable by \cite[Theorem 9.6]{G1984}.
\end{proof}

\end{document}